\documentclass[11pt,a4paper]{article}

\usepackage[T1]{fontenc}
\usepackage[utf8]{inputenc}
\usepackage{times}
\usepackage{amsmath,amssymb,amsthm}
\usepackage[a4paper,margin=30mm]{geometry}
\usepackage{fancyhdr}
\usepackage[hidelinks]{hyperref}

\newtheorem{theorem}{Theorem}[section]
\newtheorem{lemma}[theorem]{Lemma}
\newtheorem{proposition}[theorem]{Proposition}

\newtheorem{conjecture}{Conjecture}
\numberwithin{equation}{section}

\let\originalthanks\thanks
\renewcommand{\thanks}[1]{\originalthanks{\protect\raggedright#1}}

\hypersetup{
  pdftitle={Colouring graphs with a forbidden three-colourable subgraph},
  pdfauthor={Zijian Deng, Qinfei Tang, Caihong Yang},
  pdfsubject={Extremal graph theory and probabilistic combinatorics},
  pdfkeywords={chromatic number, forbidden subgraphs, independent sets}
}

\title{\bfseries Colouring graphs with a forbidden\\
three-colourable subgraph}
\author{
Zijian Deng\thanks{School of Mathematics and Statistics, Lingnan Normal University,
 Zhanjiang, China. Email: zj1329205716@163.com}.
\and
Qinfei Tang\thanks{Department of Mathematics Research, Fujian Institute of Education,
 Fuzhou, China. Email: tqf9500@126.com}.
\and
Caihong Yang\thanks{School of Mathematics and Physics, China University of Geosciences,
 Wuhan, China. Email: yangch@cug.edu.cn}.}

\date{}

\begin{document}
\maketitle

\begin{abstract}
\begin{abstract}
Let $F$ be a fixed three-colourable graph. Dhawan, Janzer and Methuku
proved that every $F$-free graph $G$ of maximum degree $\Delta$
satisfies $\chi(G)=O_F(\Delta/\log\Delta)$. We prove their conjecture
that $\chi(G)\le (1+o(1))\Delta/\log\Delta$ as $\Delta\to\infty$.

Using a weighted triangle bound, we construct a local rule for sampling
an independent set of large expected weight in a $K_{t,t,t}$-free graph.
A fixed-point argument gives a family of such rules for which
every vertex has a large inclusion probability on average over the
rules. By sampling from these rules in successive colouring rounds,
we reduce the maximum degree of the uncoloured graph.
\end{abstract}
\end{abstract}

\section{Introduction}\label{sec:intro}

A proper colouring of a graph partitions its vertices into independent
sets. Thus, if $G$ has $n$ vertices and its largest independent set has
size $\alpha(G)$, then $\chi(G)\ge n/\alpha(G)$. A disjoint union of
copies of $K_{\Delta+1}$ attains equality, since each colour class
contains at most one vertex from each clique and $\Delta+1$ colours suffice.
The same number of colours suffices for every graph of maximum degree
$\Delta$, by the greedy algorithm. How much does this bound improve if
we forbid a fixed graph $F$ as a subgraph?

For triangle-free graphs the first indication of a logarithmic saving
came from the size of a single independent set. Ajtai, Koml\'os and
Szemer\'edi~\cite{AKS1980} showed that a triangle-free graph on $n$ vertices with
average degree $d$ has an independent set of size at least
$c n\log d/d$ for an absolute $c>0$.
Shearer~\cite{r14} obtained the explicit lower bound
\[
   \alpha(G)\ge n\,\frac{d\log d-d+1}{(d-1)^2}
             =(1-o(1))\frac{n\log d}{d}\qquad(d\to\infty).
\]
When $d=\Delta$, the quantity $n\log\Delta/\Delta$ has a natural
colouring interpretation. It is the average size of a colour class
if the whole graph can be coloured with about $\Delta/\log\Delta$ colours.

Kim~\cite{r11} obtained such a colouring under the additional assumption
that the graph has girth at least five. His bound
$(1+o(1))\Delta/\log\Delta$ holds even when every vertex must take its
colour from a prescribed list of that size. Allowing $4$-cycles makes
the neighbourhoods of two vertices intersect in arbitrarily many
vertices. Johansson~\cite{Joh} nevertheless proved the list colouring
bound $O(\Delta/\log\Delta)$ for all triangle-free graphs, and
Molloy~\cite{r13} obtained the leading coefficient one in this generality.

Examples of Bollob\'as~\cite{r4} show how far a colouring bound of this
kind can go. For every fixed girth requirement there are $\Delta$-regular
graphs of arbitrarily large degree with
$\alpha(G)\le(2+o(1))n\log\Delta/\Delta$. The inequality
$\chi(G)\ge n/\alpha(G)$ therefore forces at least
$(1/2-o(1))\Delta/\log\Delta$ colours. If $F$ contains a cycle, taking
the girth greater than $|V(F)|$ makes these examples $F$-free. Thus the
same obstruction to a smaller order of growth persists for every such
$F$. Alon, Krivelevich and Sudakov \cite {r1} proposed a matching upper bound,
up to a constant depending on the forbidden graph.

\begin{conjecture}[{\cite {r1}}]\label{conj:aks}
For every fixed graph $F$ there is a constant $C_F>0$ such that
every $F$-free graph $G$ of sufficiently large maximum degree $\Delta$
satisfies
\[
   \chi(G)\le C_F\frac{\Delta}{\log\Delta}.
\]
\end{conjecture}

One way to obtain the logarithmic saving is to look inside the
neighbourhood of a vertex. In a triangle-free graph every neighbourhood
is independent. Alon, Krivelevich and Sudakov~\cite{r1} showed that if
each neighbourhood spans at most $\Delta^2/f$ edges, where
$2\le f\le\Delta^2$, then $O(\Delta/\log f)$ colours suffice.
Vu~\cite{Vu} extended this bound to list colouring. Consider, for
example, a $K_{1,t,t}$-free graph. A copy of $K_{t,t}$ in a
neighbourhood, together with its central vertex, would form a
$K_{1,t,t}$. The K\H{o}v\'ari--S\'os--Tur\'an theorem~\cite{KST1954} therefore bounds
the number of edges in each neighbourhood by
$O_t(\Delta^{2-1/t})$.
For fixed $t$ this gives $\log f\ge (1/t-o(1))\log\Delta$, which is
how Alon, Krivelevich and Sudakov~\cite{r1} established Conjecture~\ref{conj:aks}
for subgraphs of $K_{1,t,t}$.

The dependence on $t$ led to a more precise question. Anderson,
Bernshteyn and Dhawan obtained an upper bound with coefficient one
when $F$ is bipartite~\cite{r2}, and with coefficient four for all
subgraphs $F$ of $K_{1,t,t}$~\cite{r3}. More recently, the
correspondence colouring theorem of Davies and Tan~\cite{DT}
gave coefficient one throughout the latter class. Its hypothesis holds
because each neighbourhood of a $K_{1,t,t}$-free graph is $K_{t,t}$-free.

The change from $K_{1,t,t}$ to $K_{t,t,t}$ removes precisely this
control on neighbourhoods. Already $K_{1,m,m}$ is $K_{2,2,2}$-free,
yet the neighbours of its singleton vertex span $m^2=\Delta^2/4$
edges, where $\Delta=2m$. Dhawan, Janzer and Methuku~\cite{r9}
found an ordering in which the \emph{earlier} neighbours of every
vertex span few edges. They used it to prove
$\chi(G)=O(t^6\Delta/\log\Delta)$ for $K_{t,t,t}$-free
graphs. Every three-colourable $F$ embeds in
$K_{t,t,t}$ once $t$ is at least the size of its largest colour class
in a fixed three-colouring. An $F$-free graph is then $K_{t,t,t}$-free,
so their result proves Conjecture~\ref{conj:aks} for all three-colourable
$F$. A subsequent preprint of OpenAI~\cite[Corollary~1.2]{OAI} gives
the upper bound $O_F(\Delta/\log\Delta)$ for every fixed $F$,
even for correspondence colouring.

For $K_{t,t,t}$-free graphs there is a further reason to ask for
coefficient one. Dhawan, Janzer and Methuku~\cite{r9}
proved that Shearer's estimate~\cite{r14}
$\alpha(G)\ge(1-o(1))n\log d/d$ continues to hold for every fixed
$t$ as the average degree $d$ tends to infinity. In particular, a
regular graph in this larger class still has an independent set large
enough to serve as an average colour class at that scale. Can one cover
the entire graph with at most $(1+o(1))\Delta/\log\Delta$ independent
sets? Dhawan, Janzer and Methuku \cite{r9} conjectured that one can.

\begin{conjecture}[{\cite{r9}}]\label{conj:djm}
Fix a three-colourable graph $F$. Every $F$-free graph $G$ of maximum
degree $\Delta$ satisfies
\[
   \chi(G)\le (1+o(1))\frac{\Delta}{\log\Delta}
   \qquad\text{as }\Delta\to\infty .
\]
\end{conjecture}

Our main result in this paper proves Conjecture \ref{conj:djm}. 

\begin{theorem}\label{thm:main}
For every fixed three-colourable graph $F$ and every $\varepsilon>0$,
there is a threshold $\Delta_0=\Delta_0(F,\varepsilon)$ such that every
$F$-free graph $G$ with maximum degree $\Delta=\Delta(G)\ge\Delta_0$
satisfies
\[
   \chi(G)\le (1+\varepsilon)\frac{\Delta}{\log\Delta}.
\]
\end{theorem}

The distinction between a large independent set and a colouring
determines what our proof needs from a random independent set $I$.
Suppose the current graph has maximum degree at most $d$. A lower
bound on $\mathbb E|I|$ controls the sum of the inclusion probabilities
over all vertices. To reduce the maximum degree, however, we must
cover enough neighbours of each vertex of degree close to $d$. A large
sum over the whole graph could leave one such neighbourhood untouched.
We therefore allow a weight at each vertex and estimate the expected
weight of $I$. The structural input is the bound of Dhawan, Janzer and
Methuku~\cite{r9} on the total number of triangles in every
induced subgraph. We turn it into a weighted triangle bound and use
it to construct $I$ from local random choices. A fixed-point argument
then produces a family of sampling rules for which each vertex has
inclusion probability at least $(1-O(\eta))\log d/d$, averaged over
the family, for any sufficiently small fixed $\eta>0$.

Using each rule equally often, we take about $\eta d/\log d$ independent
samples and give each set a fresh colour. A vertex lying in several
sets may take any one of their colours. Each vertex is covered with
probability at least $\eta-O(\eta^2)$. A cap on the number of neighbours
in a single sample gives concentration in each neighbourhood~\cite{r5}, and local
dependence allows the local lemma~\cite[p.~616]{r10} to enforce the resulting bounds
simultaneously. One round therefore reduces the degree bound by at least
$(\eta-O(\eta^2))d$. Summing the colour costs over the successive
rounds gives a leading coefficient of at most
$\eta/(\eta-O(\eta^2))$, which tends to one as $\eta\to0$.

Section~\ref{sec:previous} records the results used in the proof.
Section~\ref{sec:colouring} deduces Theorem~\ref{thm:main} from the
weighted sampling theorem, which we prove in
Section~\ref{sec:proofsampling}.

\section{Notations and previous results}\label{sec:previous}

All graphs are finite and simple, and all logarithms are natural.
Write $\Delta(H)$ for the maximum degree of $H$ and $N_H(x)$ and
$N_H[x]$ for the open and closed neighbourhoods of $x$, respectively. For $A\subseteq V(H)$, write $H[A]$ for the induced subgraph
on $A$ and $H-A$ for the induced subgraph on its complement. For a weight
vector $w$ write $w(A)=\sum_{x\in A}w_x$. If $w$ is nonnegative, let
\[
  \Lambda_x=w(N_H(x)),\qquad
  T_H(w)=\sum_{\{x,y,z\}\text{ a triangle of }H}w_xw_yw_z .
\]
Each triangle is counted once. Throughout, $t$ is fixed. Constants with
subscripts may depend on the indicated parameters. Error estimates are
uniform in the order of the graph. 
A sampling rule on a given graph assigns independent random labels to its
vertices. It has \emph{dependence radius} $R$ if the decision at $x$ is a
function of the labelled ball of radius $R$ about $x$. Any deterministic
vertex data used by the rule, including vertex weights, are fixed before
the labels are drawn and are read on the same ball. Thus, after fixing the
graph and these data, decisions supported on disjoint sets of labels are
independent. A label may have several independent coordinates.

Every induced subgraph of a $K_{t,t,t}$-free graph is again $K_{t,t,t}$-free.
We can therefore apply the following triangle bound to the random induced
subgraphs used to estimate $T_H(w)$.
\begin{lemma}[{\cite {r9}}]\label{lem:triangles}
For every integer $t\ge1$ there is a constant $C_t^{(0)}$ such that every
$K_{t,t,t}$-free graph of order $n$ and maximum degree at most $\Delta$
contains at most $C_t^{(0)}n\Delta^{2-1/t^2}$ unordered triangles.
\end{lemma}
To apply this bound after sampling vertices independently, we first remove
vertices whose sampled degree is too large. The following Chernoff bound
controls the probability that a given sampled triangle loses a vertex
in this step.
\begin{lemma}[\cite{r13}]\label{lem:chernoff}
If $Z$ is a sum of independent indicator variables and $\mathbb E Z\le m$,
then for $0<h\le m$ we have
$\Pr(Z>m+h)\le \exp(-h^2/(3m))$.
\end{lemma}
In a colouring round, each independent set that we sample covers a bounded
number of vertices in a given neighbourhood. The samples are independent
across draws, so the next lemma controls how many neighbours remain uncovered.
\begin{lemma}[{\cite{r5}}]\label{lem:covering}
Let $A_1,\ldots,A_m$ be independent random subsets of a finite set $W$
with $|W|\le d$, where $d>0$. Suppose $|A_j|\le B$ almost surely for
each $j$, where $B>0$. Then $U=|W\setminus\bigcup_{j=1}^m A_j|$ satisfies
\[
  \Pr(U-\mathbb E U\ge h)\le \exp\!\left(-\frac{h^2}{2Bd}\right)
  \qquad(h>0).
\]
\end{lemma}
To reduce the maximum degree, we need this coverage estimate to hold in
every neighbourhood at once. Since sufficiently distant neighbourhoods
depend on disjoint sets of random labels, we can use the local lemma to
avoid all the exceptional events simultaneously.
\begin{lemma}[{\cite{r10}}]\label{lem:lll}
Suppose a finite family of events, each of probability at most $p$, has
a dependency graph of maximum degree at most $h$. If $4p(h+1)\le1$,
then with positive probability none of the events occurs.
\end{lemma}
The sampling rules used in each round depend on a common vector of vertex
weights. We use the following fixed-point theorem to choose these weights
so that the inclusion probability, averaged over the rules, meets the
required lower bound at every vertex.
\begin{theorem}[{\cite{r6}}]\label{thm:brouwer}
Every continuous self-map of a nonempty finite-dimensional closed
simplex has a fixed point.
\end{theorem}

\section{Proof of Theorem \ref{thm:main}}\label{sec:colouring}
Since every fixed three-colourable graph $F$ is a subgraph of $K_{t,t,t}$
for some $t$, it suffices to colour $K_{t,t,t}$-free graphs. We begin by
sampling a random independent set in such a graph. We assign weights to
the vertices so that a lower bound on the expected weight of the set can
later be used to bound the inclusion probability of each vertex. The
following theorem gives the required weighted estimate using a local
sampling rule. For fixed weights, this ensures that membership decisions
at sufficiently distant vertices are independent.
\begin{theorem}\label{lem:sampling}
Fix integers $t\ge1$ and $k\ge4$. For every sufficiently large $\Delta$ in
terms of $t$ and $k$, there is a sampling rule with the following property.
Given a $K_{t,t,t}$-free graph $H$ with $\Delta(H)\le\Delta$ and
weights $u_x\in[\Delta^{-k},1]$, it produces an independent set $I$ satisfying
\[
   \mathbb E\,u(I)\ge (1-o_{t,k}(1))\frac{\log\Delta}{\Delta}\,u(V(H)).
\]
For each $x$, membership in $I$ is a measurable function of the weights
and independent vertex labels on the ball of radius $(\log\Delta)^{C_{t,k}}$
about $x$, given the graph on that ball and the parameters $\Delta,t,k$.
The error tends to zero as $\Delta\to\infty$, uniformly in $H$ and $u$.
\end{theorem}

The proof is given in Section~\ref{sec:proofsampling}. Theorem~\ref{lem:sampling} bounds the expected weight of a sampled
independent set. In each round of the colouring argument, we colour
the union of several sampled independent sets. The degree of each
remaining vertex is then the number of its uncoloured neighbours.
To bound the expected number of such neighbours, we use a fixed family
of sampling rules and sample equally often from each rule. The next
proposition gives a lower bound, valid for every vertex, on its
inclusion probability averaged over these rules. It also bounds the
number of neighbours of any vertex that a single sample can cover.
This second bound allows us to apply Lemma~\ref{lem:covering} to
control the probability that the number of uncoloured neighbours
exceeds its expectation by a given amount.

\begin{proposition}\label{prop:marginals}
Fix $0<\eta<1/40$ and put $k=\lceil4/\eta\rceil$.
Let $G$ be a $K_{t,t,t}$-free graph of maximum degree at most $d$, where $d$ is
sufficiently large in terms of $t$ and $\eta$. There are $k$ rules for sampling
independent sets $I_1,\ldots,I_k$ of $G$, each of dependence radius at most
$(\log d)^{C_{t,\eta}}$, such that
\begin{align*}
 |N_G(v)\cap I_i|&\le B:=\lceil(1+\eta)d^{1-\eta}\rceil
   &&\text{almost surely, for every $v$ and $i$,}\\
 \frac1k\sum_{i=1}^k\Pr(x\in I_i)&\ge(1-6\eta)\frac{\log d}{d}
   &&\text{for every $x\in V(G)$.}
\end{align*}
\end{proposition}

\begin{proof}
\emph{Arbitrary positive weights.}
First let $H$ have degree bound $\Delta$ as in Theorem~\ref{lem:sampling}, and assign
arbitrary positive weights $b_x$ to its vertices. We separate ranges of weights
so that the theorem applies within each range and edges joining sampled vertices in different
ranges can be dealt with at small cost. Write $\ell_x=\lfloor\log b_x/\log\Delta\rfloor$.
For rule $i\in\{1,\ldots,k\}$, discard all vertices in levels congruent to
$i,i+1,i+2$ modulo $k$. The remaining integers form intervals of length $k-3$.
If $a$ is the upper endpoint of such an interval, use weights
$u_x=\Delta^{-(a+1)}b_x$ for the vertices whose levels lie in it. The endpoint $a$
is determined by $i$ and $\ell_x$, including when some levels are empty. Since
the lowest level in the interval is $a-k+4$, these weights lie in $[\Delta^{-k},1]$.

Apply Theorem~\ref{lem:sampling} on the subgraph induced by the vertices of
each interval, using their vertex labels, and take the union of the samples.
Inside an interval the scaling is constant, so the same expected weight
fraction is obtained in the original weights $b$. To make the union independent,
simultaneously delete every sampled vertex with a sampled neighbour in a higher
interval. Each deleted vertex $x$ has a witness $y$ at least four levels higher,
so $b_x\le \Delta^{-3}b_y$. Charge $x$ to one such witness. Since $y$ has at most
$\Delta$ neighbours, the total charge to $y$ is at most $\Delta^{-2}b_y$. Thus the loss
over all intervals is at most $\Delta^{-2}b(V(H))$. Write $J_i$ for the resulting
independent set. Each vertex belongs to a retained interval for exactly $k-3$
choices of $i$, whence
\begin{equation}\label{eq:unbounded-weights}
 \frac1k\sum_{i=1}^k\mathbb E\,b(J_i)
 \ge \left(1-\frac3k-o_{t,k}(1)\right)\frac{\log\Delta}{\Delta}\,b(V(H)).
\end{equation}
Here $\Delta^{-2}=o(\log\Delta/\Delta)$. The test for a sampled neighbour in a higher interval
adds at most one to the dependence radius.

\smallskip
\emph{A bound in every neighbourhood.}
Return to $G$ and keep each vertex independently with probability $p=d^{-\eta}$,
obtaining $X$. For each $v\in V(G)$ with $|N_G(v)\cap X|>B$, remove all its
neighbours from $X$, making these removals simultaneously. The resulting set
$X'$ satisfies $|N_G(v)\cap X'|\le B$ for every $v$, including vertices outside
$X'$. In particular $G[X']$ has maximum degree at most $B$.

We estimate the cost of these removals for each vertex since the weights $b$
may be concentrated on a single vertex. Conditional on $x\in X$, a neighbour
$v$ of $x$ has $1+Z$ neighbours in $X$, where $Z$ is a sum of independent
indicators of mean at most $pd$. For large $d$,
$B-1\ge (1+\eta/2)pd$. Lemma~\ref{lem:chernoff} and a union bound over the at
most $d$ neighbours of $x$ therefore give
\[
 \Pr(x\in X')\ge p\bigl(1-d\exp(-\eta^2pd/12)\bigr).
\]
Given $X'$, apply~\eqref{eq:unbounded-weights} on $G[X']$ with $\Delta=B$ and fresh
labels. Every resulting set satisfies the neighbourhood bound. Moreover,
$\mathbb E\,b(X')\ge p(1-o(1))b(V(G))$ uniformly in $b$. The smaller degree
bound compensates for the initial retention probability, since
\[
 p\frac{\log B}{B}
 =\left(\frac{1-\eta}{1+\eta}+o(1)\right)\frac{\log d}{d}.
\]
Write $\pi_x(b)$ for the inclusion probability at $x$ averaged over the $k$
rules so obtained. As $(1-3/k)(1-\eta)/(1+\eta)>1-4\eta$, averaging over
$X'$ gives, for sufficiently large $d$,
\begin{equation}\label{eq:subsampled-weights}
 \sum_x b_x\pi_x(b)\ge q_0\sum_x b_x,
 \qquad q_0=(1-4\eta)\frac{\log d}{d}.
\end{equation}
Testing membership in $X'$ requires labels within distance two. A ball of
radius $r$ in $G[X']$ around a retained vertex is determined by the original
radius-$r$ ball and the retention status of its vertices. The radius of the
combined rule is consequently at most $(\log d)^{C_{t,\eta}}$.

\smallskip
\emph{Choosing a common weight vector.}
Suppose $n=|V(G)|\ge1$, the empty graph being immediate. Let
$\mathcal A=\{a\in[0,1]^{V(G)}:\sum_x a_x=1\}$.
The level boundaries in the first step can cause jumps in $\pi_x$. To obtain
continuous functions on $\mathcal A$, use independent uniform variables
$Y_x\in[1,2]$ and set
\[
 \sigma=\eta\frac{\log d}{d},\qquad b_x=a_x+\frac{\sigma Y_x}{n},
 \qquad m_x(a)=\mathbb E_Y\,\pi_x(b).
\]
Conditional on $Y$, the thinning and sampling labels are fresh and independent,
so $\pi_x(b)$ is the conditional average marginal. The explicit rule of
Theorem~\ref{lem:sampling} is measurable in its weights and labels.
Level assignment, thinning and deletion are also measurable, so integrating
over the auxiliary labels gives each $\pi_x$ as a
bounded Borel function. Upon extending $\pi_x$ by zero outside the positive
orthant, $m_x(a)$ is its average over $a+[\sigma/n,2\sigma/n]^n$. The measure
of the symmetric difference of this box and a translate tends to zero with
the translation distance. This proves continuity even at the boundary of
$\mathcal A$.

The perturbation adds at most $2\sigma$ to the total weight. By
\eqref{eq:subsampled-weights} and $0\le\pi_x(b)\le1$, for every realization of
$Y$ we have $\sum_x a_x\pi_x(b)\ge q_0\sum_x b_x-2\sigma\ge q_0-2\sigma$.
Hence, with $q=q_0-2\sigma=(1-6\eta)\log d/d$,
\begin{equation}\label{eq:all-weight-tests}
 \sum_x a_xm_x(a)\ge q\qquad\text{for every }a\in\mathcal A .
\end{equation}

Define the deficit $s_x(a)=\max\{q-m_x(a),0\}$ and the continuous map
\[
 \Phi:\mathcal A\longrightarrow\mathcal A,\qquad
 \Phi_x(a)=\frac{a_x+s_x(a)}{1+\sum_y s_y(a)} .
\]
The numerator increases the weight of every vertex whose inclusion probability
is below the target. By Theorem~\ref{thm:brouwer}, $\Phi$ has a fixed point
$a^*$. Setting $S=\sum_x s_x(a^*)$, we obtain $S a_x^*=s_x(a^*)$ for all $x$.
If $S>0$, then $m_x(a^*)<q$ on the support of $a^*$, contradicting
\eqref{eq:all-weight-tests}. Hence $S=0$, and $m_x(a^*)\ge q$ at every vertex.

For this fixed $G$, choose $a^*$ before generating any labels. Each index $i$
specifies a separate rule with its own deterministic choice of retained levels.
Each vertex
then uses its deterministic coordinate $a_x^*$ and fresh independent labels
for the perturbation, thinning and sampling. With this choice the average
inclusion probability at $x$ is $m_x(a^*)$, each output lies inside its
retained set $X'$, and the random labels consulted at $x$ are all within the
radius established above.
\end{proof}
Now, we are ready to prove Theorem \ref{thm:main}.
\begin{proof}[Proof of Theorem~\ref{thm:main}]
Take $t$ as in the introduction, so that every $F$-free graph is
$K_{t,t,t}$-free. Fix $0<\eta<1/40$ with $(1-8\eta)^{-1}<1+\varepsilon$,
and put $k=\lceil4/\eta\rceil$.

Consider a round on a $K_{t,t,t}$-free graph $H$ of maximum degree at most $d$.
We use the degree-reduction argument of Bowen, M\'ath\'e and
Pikhurko~\cite[Sections~5--6]{r5} with the $k$ rules of
Proposition~\ref{prop:marginals}. A union $C$ of $m$ independent sets can be
coloured with $m$ fresh colours by assigning each vertex of $C$ the colour of
one set containing it. For $v\notin C$, its remaining degree is then
$|N_H(v)\setminus C|$, so it suffices to control the uncovered part of every
neighbourhood.

Let $m=k\lceil\eta d/(k\log d)\rceil$ and take $m/k$ samples from each rule,
using independent labels for all $m$ samples. Equal multiplicities allow the
average marginal in Proposition~\ref{prop:marginals} to control the probability
of missing each vertex. Indeed, with $p_i(x)=\Pr(x\in I_i)$ and $C$ the union
of the samples,
\[
 \Pr(x\notin C)=\prod_{i=1}^k(1-p_i(x))^{m/k}
 \le \exp\!\left(-\frac{m}{k}\sum_{i=1}^k p_i(x)\right)
 \le e^{-\eta(1-6\eta)}\le 1-\eta+7\eta^2 .
\]
The last bound follows from $e^{-z}\le1-z+z^2/2$ for $z\ge0$.
Summing over the neighbours of $v$ gives
$\mathbb E U_v\le(1-\eta+7\eta^2)d$, where $U_v=|N_H(v)\setminus C|$.

Set $\theta=1-\eta+8\eta^2$. The threshold $\theta d$ is at least
$\eta^2d$ above $\mathbb E U_v$. Each sample covers at most $B$ vertices of
$N_H(v)$, so Lemma~\ref{lem:covering} applied to these $m$ independent
subsets of $N_H(v)$ gives
\[
 \Pr(U_v>\theta d)
 \le\exp\!\left(-\frac{(\eta^2d)^2}{2Bd}\right)
 \le\exp(-c_\eta d^\eta)
\]
for some $c_\eta>0$. The event $U_v>\theta d$ is determined by the labels
within distance $R+1$ of $v$, where $R\le(\log d)^{C_{t,\eta}}$. It is
independent of the collection of events centred at distance greater than
$2R+2$ from $v$. Thus the maximum dependency degree plus one is at most
$(2d)^{2R+3}$. Since $(2R+3)\log(2d)=o(d^\eta)$, we have
$4(2d)^{2R+3}\exp(-c_\eta d^\eta)<1$ for sufficiently large $d$.
Lemma~\ref{lem:lll} therefore ensures that all events can be avoided
simultaneously. We have found a partial colouring with $m$ colours for which the residual
maximum degree is at most $\theta d$.

Now let $G$ be an $F$-free graph with maximum degree $\Delta=\Delta(G)$.
Start with $d_0=\Delta$ and put $d_j=\theta^j\Delta$. The graph remaining
after $j$ rounds is an induced subgraph of $G$, so it is $K_{t,t,t}$-free.
By induction, its maximum degree is at most $d_j$. Stop at the first $J$
with $d_J<\Delta/(\log\Delta)^2$.
This choice keeps every $d_j$ used for sampling above the threshold required
by the preceding argument and leaves a graph colourable greedily with
$d_J+1=o(\Delta/\log\Delta)$ fresh colours. Since $J=O_\eta(\log\log\Delta)$ and
$\log d_j\ge\log\Delta-2\log\log\Delta$ for $j<J$, the total number of colours is at
most
\begin{align*}
 \sum_{j<J} k\left\lceil\frac{\eta d_j}{k\log d_j}\right\rceil+d_J+1
 &\le \frac{\eta}{1-\theta}\frac{\Delta}{\log\Delta-2\log\log\Delta}+kJ+d_J+1\\
 &=\left(\frac{1}{1-8\eta}+o_{t,\eta}(1)\right)\frac{\Delta}{\log\Delta}.
\end{align*}
The factor $\eta/(1-\theta)$ compares the colour cost of one round with its
guaranteed degree reduction. Our choice of $\eta$ makes this factor strictly
less than $1+\varepsilon$, which gives the claimed bound for all sufficiently
large $\Delta$.
\end{proof}

\section{ Proof of Theorem \ref{lem:sampling}}\label{sec:proofsampling}

We prove Theorem~\ref{lem:sampling}. Each vertex $x$ has a prescribed
weight $u_x$. We shall assign it a time-dependent rate $w_x$ at which
it is marked. Selecting a marked vertex excludes its neighbours from
the independent set, so we must compare the weight gained at $x$
with the loss incurred by deleting its closed neighbourhood. In the
weighted sum of these deletion costs, the common neighbours of the
endpoints of an edge contribute a triangle term. We first bound this
term for arbitrary rates. We then choose the evolution of the rates
so that a negative quadratic term in the potential drift absorbs it.

Fix $t$ and put $\delta=1/t^2$. Recall that $\Lambda_x$ denotes the
sum of the rates in $N_H(x)$ and $T_H(w)$ the total weight of the
triangles of $H$, a triangle $\{x,y,z\}$ having weight $w_xw_yw_z$.

\begin{lemma}\label{lem:weighted-triangles}
There are constants $M_0(t)$ and $C_t$ such that, for $M\ge M_0(t)$,
every $K_{t,t,t}$-free graph $H$ and every choice of nonnegative
vertex weights $w$ satisfy
\[
 T_H(w)\le C_t M^{-\delta/3}
          \sum_{x\in V(H)}w_x(Mw_x+\Lambda_x)^2.
\]
\end{lemma}

\begin{proof}
Write $b_x=Mw_x+\Lambda_x$. We first bound the triangle weight in a
set $A\subseteq V(H)$ on which $b_x\le B$, where $B>0$. Include each
$x\in A$ in $S$ independently with probability $Mw_x/B$. The two
summands in $b_x$ ensure, respectively, that this probability is at
most one and that the expected number of sampled neighbours of $x$ is
at most $M$. Delete from $S$ all vertices whose degree in $H[S]$
exceeds $2M$, leaving $S'$.

Condition on the inclusion in $S$ of a fixed positive-weight triangle
$\{x,y,z\}\subseteq A$. The degree of $x$ is now two plus a sum of
independent indicators of mean at most $M$. For $M\ge4$, deletion of
$x$ requires this sum to exceed $2M-2\ge 3M/2$. By
Lemma~\ref{lem:chernoff}, the conditional probability of losing at least
one of the three vertices is at most $3e^{-M/12}\le 1/2$ for $M$
large enough. Thus the expected number of triangles in $H[S']$ is at
least $\tfrac12(M/B)^3T_{H[A]}(w)$. Since $H[S']$ is $K_{t,t,t}$-free
and has maximum degree at most $2M$, Lemma~\ref{lem:triangles} bounds
this expectation by $C_t^{(0)}(2M)^{2-\delta}\mathbb E|S'|$. Using
$\mathbb E|S'|\le (M/B)\sum_{x\in A}w_x$ gives
\begin{equation}\label{eq:scale-triangle}
 T_{H[A]}(w)\le C'_t B^2 M^{-\delta}\sum_{x\in A}w_x.
\end{equation}

To sum this estimate over different values of $b_x$, temporarily fix
$0<\rho\le 1/2$. Assign each positive-weight triangle to a vertex
$x$ at which $b_x$ is largest, breaking ties arbitrarily. Associate
with $x$ the power of two $B$ for which $B/2<b_x\le B$.
If another vertex $y$ of the triangle has $b_y<\rho B$, the total
weight of triangles of this type assigned to $x$ is at most
\[
 w_x\sum_{\substack{y\sim x\\ b_y<\rho B}} w_y\Lambda_y
 \le \rho B w_x\Lambda_x
 \le 2\rho w_xb_x^2.
\]
Indeed, the third vertex belongs to $N_H(y)$, whose total weight
$\Lambda_y$ is at most $b_y$.

Every remaining triangle at scale $B$ lies in
$A_B=\{y:\rho B\le b_y\le B\}$. By \eqref{eq:scale-triangle}, the
combined weight of these triangles over all dyadic scales $B$ is at most
\[
 C'_t M^{-\delta}
 \sum_{y:\,b_y>0}w_y
 \sum_{b_y\le B\le b_y/\rho} B^2
 \le 2C'_t M^{-\delta}\rho^{-2}\sum_y w_y b_y^2,
\]
where the last inequality sums a geometric series. The two
contributions have coefficients of orders $\rho$ and
$M^{-\delta}\rho^{-2}$. Taking $\rho=M^{-\delta/3}$ makes them equal
in order and proves the assertion.
\end{proof}

Fix the degree bound $\Delta$ from Theorem~\ref{lem:sampling} throughout
the sampling process. Put $L=\log\Delta$ and $M=L^{12t^2}$. This choice gives
$M^{-\delta/3}=L^{-4}$ in Lemma~\ref{lem:weighted-triangles}, while
$\log M=O_t(\log L)=o(L)$. The first property controls the loss from
triangles. The second preserves the leading term in the initial
potential. Take $\Delta$ large enough that $\Delta>4M$.

We adapt the potential of Davies, Dhawan, Methuku, Nguyen and
Seo~\cite[Section~4.1]{r7}. For $z\ge0$ and $u>0$ define
\[
 f(z)=\int_0^1\frac{dh}{M+hz},\qquad
 U_u(w)=\inf_{z\ge0}\{uf(z)+zw^2\}\quad (w\ge0).
\]
Thus $f(0)=1/M$ and $f(z)=\log(1+z/M)/z$ for $z>0$.
The integral shows that $f$ is strictly decreasing and strictly
convex, and $(zf(z))'=1/(M+z)$. In particular $0\le U_u(w)\le u/M$.
Whenever $w^2=-uf'(z)$ for some $z>0$, strict convexity gives the
unique minimizer and differentiation gives
\begin{equation}\label{eq:scalar-potential}
 U_u(w)=uf(z)+zw^2,\qquad U_u'(w)=2zw,\qquad
 zw^2=uf(z)-\frac{u}{M+z}.
\end{equation}

For a graph $H$ with target weights $u_x$ and rates $w_x$, write
\[
 P_H(w)=\sum_{x\in V(H)}U_{u_x}(w_x)
             -2\sum_{xy\in E(H)}w_xw_y.
\]
We first calculate the drift along any differentiable choice of rates
with interior minimizers $z_x$. All sums below refer to the fixed graph
$H$. For $U_x=U_{u_x}(w_x)$ set
\[
 S=\sum_xu_xw_x,\qquad e_x=z_xw_x-\Lambda_x,\qquad
 \mathcal D=\sum_x w_xe_x^2.
\]
A mark at $x$ deletes $N_H[x]$, so the sum of the deletion costs
weighted by their rates is
\[
 \mathcal L=\sum_xw_x\bigl(P_H(w)-P_{H-N_H[x]}(w)\bigr),
\]
where the remaining vertices retain their rates. We expand this sum by counting the vertex and edge terms removed by
each deletion, as in~\cite[proof of Lemma~4.3, equations (4.5)--(4.6)]{r7}.
The term $U_x$ is removed precisely when $v\in N_H[x]$, so its
coefficient in $\mathcal L$ is $w_x+\Lambda_x$. An edge $xy$ is removed
precisely when $v\in N_H[x]\cup N_H[y]$. Since $x$ and $y$ are adjacent,
\[
  w(N_H[x]\cup N_H[y])
  =\Lambda_x+\Lambda_y-w(N_H(x)\cap N_H(y)).
\]
It follows that
\begin{align*}
  \mathcal L
  &= \sum_x (w_x+\Lambda_x)U_x
     -2\sum_{xy\in E(H)} w_xw_y(\Lambda_x+\Lambda_y) \\
  &\qquad
     +2\sum_{xy\in E(H)} w_xw_y\,w(N_H(x)\cap N_H(y)) \\
  &= \sum_x \bigl((w_x+\Lambda_x)U_x-2w_x\Lambda_x^2\bigr)
     +6T_H(w).
\end{align*}
In the second equality, collecting the terms at each endpoint gives
$\sum_x w_x\Lambda_x\sum_{y\in N_H(x)}w_y=\sum_x w_x\Lambda_x^2$.
In the common-neighbour sum, each triangle contributes the product of
its three vertex weights once for each of its three edges.
On the other hand, differentiating the vertex and edge terms gives
$dP_H/ds=2\sum_x(z_xw_x-\Lambda_x)\dot w_x$.
Substituting $\Lambda_x=z_xw_x-e_x$ into their difference yields
\begin{align}
 \mathcal L-\frac{dP_H}{ds}
 &= \sum_x\bigl((1+z_x)w_xU_x-2z_x^2 w_x^3\bigr)
       +6T_H(w)-2\mathcal D \notag\\
 &\quad+\sum_x e_x\bigl(4z_xw_x^2-U_x-2\dot w_x\bigr).
 \label{eq:drift-expansion}
\end{align}

The last sum can have either sign, since $\Lambda_x$ depends on the
current graph. We can cancel its coefficient by prescribing a rate
depending only on the target weight and time. Equating
$2\dot w$ with $4zw^2-U_u(w)$ and using \eqref{eq:scalar-potential}
gives the equation
\begin{equation}\label{eq:ode}
 \dot w=zw^2-\frac{u}{2(M+z)}
       =u\left(f(z)-\frac{3}{2(M+z)}\right),\qquad w^2=-uf'(z).
\end{equation}
For a vertex of weight $u$, start this evolution with
$w_u(0)=\sqrt{-uf'(\Delta)}$, so the initial minimizer is $\Delta$. At this
choice the term $\Delta\sum_x w_x(0)^2$ in the vertex potentials covers
$2\sum_{xy\in E(H)}w_x(0)w_y(0)$ whenever $\Delta(H)\le \Delta$.
Write $z_u(s)$ for the minimizer along the solution,
$A_u(s)=\int_0^s w_u(v)\,dv$, and $T_*=ML^2$.

\begin{lemma}\label{lem:rates}
For every $u>0$, the solution of \eqref{eq:ode} exists for all $s\ge0$
and satisfies
\[
 \begin{gathered}
 Mw_u(s)\le C\sqrt u,\qquad
 \frac{U_u(w_u(s))}{w_u(s)}\le C\sqrt{uL},\\
 0\le\frac{\dot w_u(s)}{w_u(s)}\le z_u(s)w_u(s)\le\sqrt{uL},\qquad
 A_u(T_*/\sqrt u)\ge cL^2,
 \end{gathered}
\]
where $c,C>0$ are absolute constants.
\end{lemma}

\begin{proof}
Put $a=z/M$ and define
\[
 g(a)=\log(1+a)-\frac{a}{1+a},\qquad
 h(a)=\log(1+a)-\frac{3a}{2(1+a)}.
\]
Then $zw=\sqrt{u g(a)}$ and $\dot w=u h(a)/z$. Since
$h'(a)=(a-1/2)/(1+a)^2$, $h(0)=0$ and $h(1)<0<h(2)$, the function
$h$ has a unique positive zero $a_*\in(1,2)$ and is positive above
$a_*$. The map $z\mapsto\sqrt{-uf'(z)}$ has strictly negative
derivative on $[a_*M,\Delta]$. Thus \eqref{eq:ode} is a smooth autonomous
equation in $w$ on the corresponding interval of rates. Its vector
field is positive below the upper endpoint and vanishes at that
endpoint. Existence and uniqueness therefore give a global increasing
solution with $a_*M< z_u(s)\le \Delta$.

Over this range, $0<g(a_*)\le g(a)\le\log(1+\Delta/M)\le L$.
Consequently $zw\le\sqrt{uL}$ and $Mw=\sqrt{ug(a)}/a\le C\sqrt u$.
Also
\[
 \frac{U_u(w)}w=\sqrt u
 \left(\frac{\log(1+a)}{\sqrt{g(a)}}+\sqrt{g(a)}\right)
 \le C\sqrt{uL},
\]
since $\log(1+a)\le g(a)+1$. Equation \eqref{eq:ode} and
$h(a)\ge0$ now give $0\le\dot w/w\le zw$.

The scaling $w_u(s)=\sqrt u\,w_1(\sqrt u\,s)$ follows by uniqueness in
\eqref{eq:ode}. Integrating gives $A_u(s)=A_1(\sqrt u\,s)$, so it suffices
to estimate $A_1(T_*)$. While $z_1(s)\ge4M$, the ratio
$\dot w_1/w_1=h(a)/\sqrt{g(a)}$ has a positive absolute lower bound,
since it is positive and continuous on $[4,\infty)$ and tends to infinity.
At $z=4M$ the rate is $\sqrt{g(4)}/(4M)$, at most $\Delta/(4M)$ times
its initial value $\sqrt{g(\Delta/M)}/\Delta$. It follows that $z_1(s)$ reaches
$4M$ within time $O(L)$. For the remainder of the interval $[0,T_*]$
the rate is at least $\sqrt{g(4)}/(4M)$. Since $T_*=ML^2$,
integration gives $A_1(T_*)\ge cL^2$.
\end{proof}

\begin{lemma}\label{lem:potential}
For $\Delta$ sufficiently large in terms of $t$, every $K_{t,t,t}$-free
graph $H$ with positive target weights $u_x$ and rates
$w_x=w_{u_x}(s)$ satisfies, for every $s\ge0$,
\[
 \mathcal L-\frac{dP_H}{ds}\le (1+C_t L^{-3})S-\mathcal D .
\]
\end{lemma}

\begin{proof}
Equation \eqref{eq:ode} cancels the last sum in
\eqref{eq:drift-expansion}. By \eqref{eq:scalar-potential} and
$w^2=-uf'(z)$, the remaining vertex term is
\begin{align*}
 (1+z)wU_u(w)-2z^2w^3
 &=uw\bigl((1+z)f(z)+z(z-1)f'(z)\bigr)\\
 &=uw\left(2f(z)+\frac{z-1}{M+z}\right)
 \le uw(1+2/M).
\end{align*}
It remains to bound $6T_H(w)$. By Lemma~\ref{lem:rates},
$Mw_x+\Lambda_x=Mw_x+z_xw_x-e_x\le C\sqrt{u_xL}+|e_x|$.
Lemma~\ref{lem:weighted-triangles} and $M^{-\delta/3}=L^{-4}$ then
give
\[
 6T_H(w)\le C_t L^{-4}(LS+\mathcal D).
\]
For large $\Delta$ we have $2/M\le L^{-3}$ and $C_tL^{-4}\le1$. In
\eqref{eq:drift-expansion} the triangle contribution thus uses at most
one of the two copies of $\mathcal D$. This gives the stated bound.
\end{proof}

We compare the decrease in the potential $P$ with the weight added to
the independent set. In each short time interval, we select each marked
vertex that has no marked neighbour. Using the rate estimates in
Lemma~\ref{lem:rates}, we keep the probability of a neighbouring mark
small at negligible cost in expected potential. The expected weight
selected in the interval is then at least $(1-o(1))\int S(s)\,ds$,
where $S(s)=\sum_x u_xw_x(s)$ and the integral is over that interval.
Lemma~\ref{lem:potential}, which uses the weighted triangle bound of
Lemma~\ref{lem:weighted-triangles}, gives the corresponding upper bound
of $(1+o(1))\int S(s)\,ds$ on the expected potential drop during the
marking step. At the end of the process the graph is empty, so its
potential is zero. Summing over the intervals therefore gives a lower
bound on the expected weight selected in terms of the initial potential.
We also obtain the required dependence radius because each interval uses
only local information and there are only $(\log\Delta)^{O_{t,k}(1)}$
intervals. We now use these estimates to complete the proof of Theorem~\ref{lem:sampling}.

\begin{proof}[Proof of Theorem~\ref{lem:sampling}]
Write $H_0$ for the input graph. At time zero the minimizer defining
$U_{u_x}(w_x(0))$ is $\Delta$ for every $x$. Consequently,
\begin{align}
 P_{H_0}(w(0))
 &= f(\Delta)u(V(H_0))+\Delta\sum_{x\in V(H_0)}w_x(0)^2
                  -2\sum_{xy\in E(H_0)}w_x(0)w_y(0) \notag\\
 &\ge f(\Delta)u(V(H_0)).                                      \label{eq:initial-potential}
\end{align}
Indeed, $2w_xw_y\le w_x^2+w_y^2$ and each vertex has degree at most $\Delta$.
Since $\Delta f(\Delta)=\log(1+\Delta/M)$, this initial potential already has the required
leading term. We shall run a marking process until the active graph is
empty and bound its expected potential drop by the expected weight selected.

\smallskip
\noindent\emph{The rule.}
Put $r=L^{-4}$ and $\gamma=L^{-12}/(1+T_*\sqrt L)$.
Take $s_0=0$, $s_1=\Delta^{-2}$, and $s_{j+1}=(1+\gamma)s_j$ for $j\ge1$.
Stop at the first $J$ with $s_J\ge \Delta^{k/2}T_*$.
As $T_*=ML^2=L^{12t^2+2}$,
\[
 J=O\!\left(1+\gamma^{-1}\log(\Delta^{k/2+2}T_*)\right)=L^{O_{t,k}(1)}.
\]
For each vertex $x$ and interval $j<J$, define
$Q_{xj}=A_{u_x}(s_{j+1})-A_{u_x}(s_j)$ and assign a mark with probability
$1-e^{-Q_{xj}}$, independently for all vertex--interval pairs. These marks
may be generated from independent random labels at the vertices, each label
supplying an independent uniform coordinate for every interval.

Initially every vertex is active and $I$ is empty. In interval $j$ use the
following two updates.
\begin{enumerate}
\item Remove each active $x$ for which $s_j\sqrt{u_x}\ge T_*$. We call this
an \emph{expiry}. In the surviving graph $H'$, simultaneously remove all
$x$ for which $\sum_{y\in N_{H'}[x]}Q_{yj}>r$. We call these
\emph{excess deletions}. Write $H$ for the graph left after these updates.
\item Reveal the current marks on $H$. Add to $I$ each marked vertex
having no marked neighbour in $H$. Remove from the active graph the closed
neighbourhood in $H$ of every marked vertex.
\end{enumerate}
At time $s_J$ expire every remaining vertex. This is consistent with the
time condition since $u_x\ge \Delta^{-k}$. The selected vertices in an interval
form an independent set, and all their neighbours have been removed before
the next interval. Thus $I$ is independent. The expiry condition is
determined at the vertex itself. The excess condition then inspects one
neighbourhood, and the marking update inspects one more. Induction on $j$
therefore bounds the radius of the rule by $2J$. The rule is measurable in
the supplied weights and labels. Indeed, the scaling
$A_u(s)=A_1(\sqrt u\,s)$ from Lemma~\ref{lem:rates} makes each $Q_{xj}$
continuous in $u_x$, and each update uses finitely many comparisons.

\smallskip
\noindent\emph{Loss from expiries and excess deletions.}
For $x$ to expire at the first $s_j$ with $s_j\sqrt{u_x}\ge T_*$,
it must have received no mark in any earlier interval. Its probability
of expiry is therefore at most
\[
 e^{-A_{u_x}(s_j)}\le e^{-cL^2}
\]
by Lemma~\ref{lem:rates}. This includes expiries at $s_J$.

The excess condition limits competition between marks within an interval.
To estimate its cost, we compare the mass in that interval with the mass
accumulated by its starting time. For $j=0$, Lemma~\ref{lem:rates} and
$u_y\le1$ give $Q_{y0}\le C\Delta^{-2}/M$, so every closed-neighbourhood
sum is at most $(\Delta+1)C\Delta^{-2}/M<r$. Suppose $j\ge1$, write $s=s_j$ and
$h=s_{j+1}-s_j=\gamma s$, and let $y$ satisfy $s\sqrt{u_y}<T_*$.
Since $h\sqrt{u_yL}\le\gamma T_*\sqrt L=o(1)$, the bound on the
logarithmic derivative in Lemma~\ref{lem:rates} gives
$Q_{yj}\le2h w_{u_y}(s)$. On the interval of length
$\ell=\min\{s,1/\sqrt{u_yL}\}$ ending at $s$, the same bound gives
$w_{u_y}(v)\ge e^{-1}w_{u_y}(s)$, and hence
$A_{u_y}(s)\ge e^{-1}\ell w_{u_y}(s)$. It follows that
\begin{equation}\label{eq:interval-history}
 \frac{Q_{yj}}{A_{u_y}(s_j)}
 \le 2e\gamma\max\{1,s_j\sqrt{u_yL}\}
 \le 2e\gamma\max\{1,T_*\sqrt L\}\le L^{-9}.
\end{equation}

An excess deletion at $x$ thus requires a set of surviving neighbours
whose total past marking mass is large. To identify this set without
conditioning on its survival, we adapt the coupling of Bowen, M\'ath\'e
and Pikhurko~\cite[Section~4.1]{r5}. Fix $x$ and $j\ge1$. Expose the
marks in all intervals before $j$ outside $N_{H_0}[x]$, and run an
auxiliary process using these marks and no marks in $N_{H_0}[x]$.
On the event that $x$ is still active at $s_j$ in the original process,
the active graphs in the two runs agree up to $s_j$. Indeed, the first
discrepancy would require a mark at a vertex of $N_{H_0}[x]$ still
present at the marking update of an earlier interval. Since $x$ was also
present, that mark would have removed $x$.

Carry out the expiries at $s_j$ in the auxiliary process. If $x$ remains,
let $C$ be its closed neighbourhood in the resulting graph. Both the
presence of $x$ and the set $C$ are determined by the exposed marks.
An excess deletion of $x$ in the original process requires that $C$ exist,
that $\sum_{y\in C}Q_{yj}>r$, and that every $y\in C$ have escaped
all its own earlier marks. If either of the first two conditions fails,
the conditional probability is zero. Otherwise, the earlier marks
on $C\subseteq N_{H_0}[x]$ are independent of the exposure, so by
\eqref{eq:interval-history} the probability is at most
\[
 \exp\!\left(-\sum_{y\in C}A_{u_y}(s_j)\right)
 \le \exp\!\left(-L^9\sum_{y\in C}Q_{yj}\right)<e^{-L^5}.
\]
The same upper bound holds unconditionally.

Deleting a set $W$ at a fixed time decreases the potential by at most
$u(W)/M$, since the vertex terms are at most $u_x/M$ and the edge terms
removed are nonpositive. Each vertex has one possible expiry time and
at most $J$ opportunities for an excess deletion. Summing the expected
losses from these two types of deletion gives the upper bound
\begin{equation}\label{eq:preliminary-loss}
 \frac{e^{-cL^2}+Je^{-L^5}}{M}\,u(V(H_0))=o(\Delta^{-2})u(V(H_0)).
\end{equation}

\smallskip
\noindent\emph{Loss during the marking update.}
Fix an interval $j$ and condition on its graph $H$ immediately before
the marks are revealed. All expectations in the next calculation are
conditional on $H$. Each $x\in V(H)$ now satisfies
$\sum_{y\in N_H[x]}Q_{yj}\le r$, since excess deletions only shrink the
neighbourhoods of the remaining vertices.

To apply the differential inequality of Lemma~\ref{lem:potential}, realize
the mark at each $y\in V(H)$ as the event that an independent Poisson
process of intensity $w_y(s)$ has an arrival in $(s_j,s_{j+1}]$. For
$s_j\le s\le s_{j+1}$ let $H_s$ be obtained from $H$ by deleting
$N_H[y]$ for every $y$ having an arrival in $(s_j,s]$. All these
neighbourhoods are taken in the fixed graph $H$, so $H_{s_{j+1}}$ has
exactly the law of the graph left by the marking update.

For $C\subseteq V(H)$ put $h_C(s)=\sum_{y\in C}w_y(s)$ and
$b_C(s)=\int_{s_j}^s h_C(v)\,dv$. Write $C_x=N_H[x]$ and
$C_{xy}=C_x\cup C_y$. A vertex $x$ survives to $s$ precisely when $C_x$
has no arrival, and an edge $xy$ survives precisely when $C_{xy}$ has
no arrival. These events have probabilities $e^{-b_{C_x}(s)}$ and
$e^{-b_{C_{xy}}(s)}$, respectively. With $U_x=U_{u_x}(w_x(s))$ and
$U'_x=U'_{u_x}(w_x(s))$, differentiation now gives
\begin{align*}
 -\frac{d}{ds}\mathbb E P_{H_s}(w(s))
 &=\sum_{x\in V(H)}(h_{C_x}U_x-U'_x\dot w_x)e^{-b_{C_x}}\\
 &\quad -2\sum_{xy\in E(H)}
       (h_{C_{xy}}w_xw_y-\dot w_xw_y-w_x\dot w_y)e^{-b_{C_{xy}}}.
\end{align*}
Setting the exponentials to one gives $\mathcal L-dP_H/ds$ for the fixed
graph $H$. Indeed, $h_{C_x}$ is the total rate at which a
closed-neighbourhood deletion in $H$ removes $x$, and $h_{C_{xy}}$ is
the analogous rate for $xy$.

For a vertex term the exponential differs from one by at most $r$,
and for an edge term by at most $2r$, because
$b_{C_{xy}}\le b_{C_x}+b_{C_y}$. To bound the coefficients let
$a_x=\sqrt{u_xL}$ and evaluate $e_x$, $S$ and $\mathcal D$ in $H$ at
time $s$. Lemma~\ref{lem:rates} gives
\[
 U_x\le Cw_xa_x,\qquad U'_x=2z_xw_x\le2a_x,\qquad
 0\le\dot w_x\le w_xa_x,\qquad h_{C_x}\le Ca_x+|e_x|.
\]
The last estimate follows from
$h_{C_x}=w_x+z_xw_x-e_x$. Summing the edge coefficients uses the bounds
\begin{align*}
 \sum_{xy\in E(H)} h_{C_{xy}}w_xw_y
 &\le\sum_{x\in V(H)}w_x\Lambda_x h_{C_x},\\
 \sum_{xy\in E(H)}(\dot w_xw_y+w_x\dot w_y)
 &\le\sum_{x\in V(H)}w_xa_x\Lambda_x.
\end{align*}
Since $\Lambda_x\le h_{C_x}$, the sum of the absolute values of all
coefficients is at most
$C\sum_x w_x(a_x+|e_x|)^2\le C(LS+\mathcal D)$.
Replacing the exponentials by one therefore costs at most
$Cr(LS+\mathcal D)$. In Lemma~\ref{lem:potential} the term
$-\mathcal D$ absorbs $Cr\mathcal D$ for large $\Delta$, and
$rL=L^{-3}$. We obtain
\[
 -\frac{d}{ds}\mathbb E P_{H_s}(w(s))\le (1+C_tL^{-3})S(s).
\]

The same integral of $S$ controls the expected weight selected in the
interval. A vertex $x$ is selected if it is marked and each neighbour is
unmarked. Since $1-e^{-q}\ge qe^{-q}$ for $q\ge0$, its probability of
selection is at least
\[
 (1-e^{-Q_{xj}})\exp\!\left(-\sum_{y\in N_H(x)}Q_{yj}\right)
 \ge Q_{xj}\exp\!\left(-\sum_{y\in N_H[x]}Q_{yj}\right)
 \ge e^{-r}Q_{xj}.
\]
Hence the expected weight selected is at least
$e^{-r}\sum_xu_xQ_{xj}=e^{-r}\int_{s_j}^{s_{j+1}}S(s)\,ds$.
Integration of the drift bound shows that the expected potential drop
during this update is at most $e^r(1+C_tL^{-3})$ times the expected
weight selected. The inequality holds for every $H$, so we may also
average over the preceding updates.

At $s_J$ the active graph is empty and its potential is zero. Summing
the potential drops, using \eqref{eq:initial-potential} for the initial
value and \eqref{eq:preliminary-loss} for all expiries and excess
deletions, gives
\[
 \bigl(f(\Delta)-o(\Delta^{-2})\bigr)u(V(H_0))
 \le e^r(1+C_tL^{-3})\mathbb E u(I).
\]
Finally, $\Delta f(\Delta)=\log(1+\Delta/M)=L-O_t(\log L)$ and
$e^r(1+C_tL^{-3})=1+O_t(L^{-3})$. Thus $\mathbb E u(I)$ has the
asserted lower bound, with the dependence radius established above.
\end{proof}

\section*{Acknowledgements}
This work was supported by the National Natural Science Foundation of China (No.~12161073), the GDUPT Talent Recruitment Project (No.~2024rcyj1007), and the Scientific Research Funds at China University of Geosciences (Wuhan) (Project No.~2026039).

\section*{Declaration on the use of generative AI}
AI tools were used to assist in discussing proof strategies, checking proofs, and polishing the exposition of this paper. The authors have carefully reviewed all outputs from these tools and take full responsibility for the mathematical content of the manuscript.


\begingroup
\small
\begin{thebibliography}{20}
\setlength{\itemsep}{1pt}

\bibitem{AKS1980}
M. Ajtai, J. Koml\'os and E. Szemer\'edi,
\href{https://doi.org/10.1016/0097-3165(80)90030-8}{A note on Ramsey numbers},
\emph{J. Combin. Theory Ser. A} \textbf{29} (1980), 354--360.

\bibitem{r1}
N. Alon, M. Krivelevich and B. Sudakov,
Coloring graphs with sparse neighborhoods,
\emph{J. Combin. Theory Ser. B} \textbf{77} (1999), 73--82.

\bibitem{r2}
J. Anderson, A. Bernshteyn and A. Dhawan,
Colouring graphs with forbidden bipartite subgraphs,
\emph{Combin. Probab. Comput.} \textbf{32} (2023), 45--67.

\bibitem{r3}
J. Anderson, A. Bernshteyn and A. Dhawan,
Coloring graphs with forbidden almost bipartite subgraphs,
\emph{Random Structures Algorithms} \textbf{66} (2025), e70012.

\bibitem{r4}
B. Bollob\'as,
The independence ratio of regular graphs,
\emph{Proc. Amer. Math. Soc.} \textbf{83} (1981), 433--436.

\bibitem{r5}
M. Bowen, A. M\'ath\'e and O. Pikhurko,
Local independent sets and colourings of triangle-free graphs,
preprint, \href{https://hexagonmath.org/2610.00677v1}{Hexagon:2610.00677v1} (2026).

\bibitem{r6}
L. E. J. Brouwer,
\"Uber Abbildung von Mannigfaltigkeiten,
\emph{Math. Ann.} \textbf{71} (1911), 97--115.

\bibitem{r7}
E. Davies, A. Dhawan, A. Methuku, H. Nguyen and J. Seo,
Fractional colorings of $K_r$-free graphs with local demands,
preprint, \href{https://arxiv.org/abs/2611.04297}{arXiv:2611.04297} (2026).

\bibitem{DT}
E. Davies and B. Tan,
Large independent sets via neighborhood block dynamics, Glauber dynamics, and local occupancy,
preprint, \href{https://arxiv.org/abs/2611.02483}{arXiv:2611.02483} (2026).

\bibitem{r9}
A. Dhawan, O. Janzer and A. Methuku,
Independent sets and colorings of $K_{t,t,t}$-free graphs,
preprint, \href{https://arxiv.org/abs/2511.17191v2}{arXiv:2511.17191v2} (2025).

\bibitem{r10}
P. Erd\H{o}s and L. Lov\'asz,
Problems and results on 3-chromatic hypergraphs and some related questions,
in \emph{Infinite and Finite Sets},
Colloq. Math. Soc. J\'anos Bolyai \textbf{10}, North-Holland,
1975, 609--627.

\bibitem{Joh}
A. Johansson,
Asymptotic choice number for triangle free graphs,
unpublished manuscript, 1996.

\bibitem{r11}
J. H. Kim,
On Brooks' theorem for sparse graphs,
\emph{Combin. Probab. Comput.} \textbf{4} (1995), 97--132.

\bibitem{KST1954}
T. K\H{o}v\'ari, V. T. S\'os and P. Tur\'an,
\href{https://doi.org/10.4064/cm-3-1-50-57}{On a problem of K. Zarankiewicz},
\emph{Colloq. Math.} \textbf{3} (1954), 50--57.

\bibitem{r13}
M. Molloy,
The list chromatic number of graphs with small clique number,
\emph{J. Combin. Theory Ser. B} \textbf{134} (2019), 264--284.

\bibitem{OAI}
OpenAI,
\href{https://github.com/openai/math/blob/main/preprints/Correspondence-Coloring-Graphs-with-a-Forbidden-Clique-October-5-2026/correspondence-coloring-forbidden-clique.pdf}{Correspondence coloring graphs with a forbidden clique},
preprint, 5 October 2026.

\bibitem{r14}
J. B. Shearer,
A note on the independence number of triangle-free graphs,
\emph{Discrete Math.} \textbf{46} (1983), 83--87.

\bibitem{Vu}
V. H. Vu,
\href{https://doi.org/10.1017/S0963548301004898}{A general upper bound on the list chromatic number of locally sparse graphs},
\emph{Combin. Probab. Comput.} \textbf{11} (2002), 103--111.

\end{thebibliography}
\endgroup
\end{document}